\documentclass[11pt,a4paper]{article}
\usepackage[margin=28mm]{geometry}
\usepackage{amsmath,amssymb,amsthm,mathtools,xcolor}
\usepackage[T1]{fontenc}
\usepackage{lmodern}
\usepackage{microtype}
\usepackage[hidelinks,hypertexnames=false]{hyperref}

\newtheorem{theorem}{Theorem}[section]
\newtheorem{lemma}{Lemma}[section]
\newtheorem{proposition}{Proposition}[section]
\theoremstyle{remark}\newtheorem{remark}{Remark}[section]
\newcommand{\I}{\mathcal I}
\newcommand{\Hh}{\mathcal H}
\newcommand{\B}{\mathcal B}
\newcommand{\R}{\mathbb R}
\newcommand{\C}{\mathbb C}
\newcommand{\id}{\mathrm{id}}
\newcommand{\supp}{\operatorname{supp}}
\newcommand{\Crit}{\operatorname{Crit}}
\newcommand{\diver}{\operatorname{div}}
\newcommand{\Rea}{\operatorname{Re}}

\newcommand{\norm}[1]{\left\|#1\right\|}

\newcommand{\dd}{\,dx}
\newcommand{\ds}{\,dS}
\allowdisplaybreaks[2]
\title{Logarithmic stabilization of a wave\\transmission system with localized damping\thanks{This work is partially supported by the National Key R\&D Program of China under grant 2024YFA1012802, and by the NSF of China under grant 12471424. This work is also partially supported by the Scientific Research Foundations of the Education Department of Shaanxi Province under grant 24JK0364, and the Research Foundation for the Doctoral Program of Shaanxi University of Technology under grant SLGBSRCQD2026014 and grant X20240147.}}
\author{Xiaoyu Fu\thanks{School of Mathematics, Sichuan University, Chengdu 610064, China. E-mail: xiaoyufu@scu.edu.cn.}\and Zihui Liu\thanks{School of Mathematics, Sichuan University, Chengdu 610064, China. E-mail: liuzh304@163.com.}\and Hualei Zhang\thanks{School of Mathematics and Computer Science, Shaanxi University of Technology, Hanzhong 723001, China. E-mail: zhanghualei@snut.edu.cn.}}
\date{}
\begin{document}

\maketitle

\begin{abstract}
	We prove logarithmic stabilization for a wave transmission system with propagation coefficients $1$ and $0<k<1$. Localized viscous damping acts only in the slower subdomain, without a geometric control condition. A  global Carleman estimate for the associated elliptic transmission system is established using two compatible families of weight functions. Interface compatibility makes the total flux nonpositive, while strict weight comparisons absorb the local remainders. This yields an exponential resolvent bound on the imaginary axis and logarithmic decay for initial data in the domain of the generator.
\end{abstract}

\section{Introduction}

Let $n\ge2$ and let $\Omega\subset\R^n$ be a bounded connected domain with $C^4$ boundary $\Gamma=\partial\Omega$. Assume that $\Omega$ is decomposed into two connected open subdomains $\Omega_1,\Omega_2$ with $C^4$ boundaries, separated by a nonempty compact $C^4$ internal interface $\I\Subset\Omega$ without boundary, namely,
\[
\Omega=\Omega_1\cup\I\cup\Omega_2,\quad
	\Omega_1\cap\Omega_2=\varnothing,\quad
	\partial\Omega_1\cap\partial\Omega_2=\I.
\]
Set $\Gamma_j=\partial\Omega_j\setminus\I$ for $j=1,2$; either exterior boundary portion may be empty. In particular the interface and the exterior boundary are separated by a positive distance. Fix a nonempty open observation set $\omega_0\Subset\omega\subset\Omega_2$, where $\omega$ is open; such an $\omega_0$ can always be chosen. These are standing geometric assumptions throughout the paper.

Assume that there exists a constant $d_0>0$ such that
\begin{equation}\tag{1.1} d(x)=d_0\chi_\omega(x),\qquad x\in\Omega_2.\end{equation}
Let $0<k<1$ be given. We consider the following transmission wave system:
\begin{equation}\tag{1.2}\label{eq:model}
	\begin{cases}
		y_{tt}-\Delta y=0 &\text{in }\Omega_1\times(0,\infty),\\
		z_{tt}-k\Delta z+d(x)z_t=0 &\text{in }\Omega_2\times(0,\infty),\\
		y=0 &\text{on }\Gamma_1\times(0,\infty),\\
		z=0 &\text{on }\Gamma_2\times(0,\infty),\\
		y=z,\quad\partial_{\nu_1}y=-k\partial_{\nu_2}z &\text{on }\I\times(0,\infty),\\
		(y,y_t)(0)=(y_0,y_1)&\text{in }\Omega_1,\\
		(z,z_t)(0)=(z_0,z_1)&\text{in }\Omega_2,
	\end{cases}
\end{equation}
where $\nu_j$ denotes the outward unit normal vector on $\partial\Omega_j$, $j=1,2$.

Transmission wave models naturally arise in the study of wave propagation in heterogeneous media, where the propagation speed may jump across an internal interface. In the homogeneous case $k=1$, system (1.2) reduces to the classical damped wave equation. For scalar wave equations, exponential stabilization is well understood under suitable geometric assumptions, notably the geometric control condition (GCC); see, for instance, \cite{r2,r27}. Without GCC, exponential stability generally fails, but weaker decay may still hold. In some settings, polynomial stability has been established; see, for instance, \cite{r16,r33,r31}. A fundamental result of Lebeau \cite{r28} shows logarithmic decay for damped wave equations without geometric restrictions on the damping region. This logarithmic stabilization mechanism has since been extended to several related hyperbolic problems; see, e.g., \cite{r7,r12,r13,r18,r19}.

For transmission wave equations, reflection and refraction at the interface introduce additional difficulties. The propagation of energy depends on the relative wave speeds, the geometry of the subdomains, and the location of the dissipation. In particular, total internal reflection may occur for waves incident from a medium with a smaller wave speed into one with a larger wave speed; see \cite{r22}. In the present model the propagation speeds are $1$ and $\sqrt{k}$, and the damping is placed in the slower medium. The ordering $0<k<1$ will be used algebraically to control the interface flux in the Carleman estimate; no ray-geometric condition on $\omega$ is required.

Various stabilization results have been established for transmission wave systems under suitable assumptions on the coefficients, the geometry, and the dissipative mechanisms. Liu and Williams \cite{r29} proved exponential stability using energy estimates and multiplier techniques under appropriate geometric and coefficient conditions. Liu \cite{r30} and Chai \cite{r11} studied feedback mechanisms combining boundary dissipation with distributed dissipation near the transmission interface. Cavalcanti et al. \cite{r9} obtained general decay estimates for a wave--wave transmission problem with locally distributed nonlinear damping, while transmission systems with hereditary memory were considered in \cite{r10}. Dimassi et al. \cite{r14} established polynomial decay results for a wave--wave transmission system with generalized acoustic boundary conditions under suitable geometric and coefficient conditions. Further results for related transmission models can be found in \cite{r1,r8,r34}.

In contrast, logarithmic stabilization without GCC for transmission-type systems remains much less understood. We refer to Hassine \cite{r23,r24} for Euler--Bernoulli transmission equations with localized Kelvin--Voigt damping, and to Hong and Hong \cite{r26} for a transmission system coupling a Kirchhoff plate and a wave equation with localized Kelvin--Voigt damping. Related results can also be found in Fathallah \cite{r17} for hyperbolic--parabolic transmission equations and in Bellassoued \cite{r6} for an elliptic transmission problem with a transparent obstacle. These works illustrate how resolvent estimates and Carleman inequalities can be used to study decay in transmission problems with localized dissipation.

Carleman estimates provide a natural framework for obtaining quantitative estimates for transmission operators. Their construction requires particular care near the interface, where the weighted identities in the two subdomains generate boundary contributions that must be controlled together. Carleman estimates for transmission wave equations and their applications to inverse problems have been developed in \cite{r4,r5,r32}. For parabolic equations with discontinuous diffusion coefficients, Doubova, Osses and Puel \cite{r15} constructed suitable spatial weights and combined two Carleman estimates to handle critical regions. Their construction motivates the use of two families of weights in the present work.

In this paper, we study logarithmic stabilization of a wave--wave transmission system with principal coefficients $1$ and $k$, where $0<k<1$ and localized viscous damping acts in $\Omega_2$. Under the standing geometric assumptions, we construct the required weights in Appendix A and establish a global estimate without assuming a geometric control condition on the damping region.

The main difficulty lies in the interface terms produced by the separate Carleman estimates in the two subdomains: these terms have no definite sign a priori, and the mismatch of propagation speeds prevents a direct combination of the two weighted identities. To overcome this difficulty, we choose weights with a common constant trace on $\I$ and with normal derivatives satisfying $\partial_{\nu_1}\psi_{1j}=-k\partial_{\nu_2}\psi_{2j}$. The constant trace ensures that the tangential derivatives of the weights vanish on the interface. Together with $0<k<1$, these properties make the total interface contribution nonpositive. We then combine two families of weights whose strict comparison near their respective critical regions allows the corresponding local remainders to be absorbed. This gives a global Carleman estimate involving only the source terms and the observation on the damping region.

The remainder of the paper is organized as follows. Section 2 introduces the semigroup formulation and states the main results. Section 3 recalls an abstract logarithmic decay criterion and establishes a scalar Carleman estimate. Section 4 presents the weight functions and proves the global Carleman estimate for the elliptic transmission system. Section 5 establishes the resolvent estimate and deduces logarithmic decay. Appendix A contains the proof of the weight-construction lemma, including the geometric arguments for moving critical points and exchanging two interior balls.

\section{Main results}
In this section, we formulate system (1.2) as an abstract evolution equation and state the main decay result. We also state the resolvent estimate to which the proof of the logarithmic decay will be reduced.

We first introduce the energy space
\[
\Hh=\{(y,u,z,w)\in H^1_{\Gamma_1}(\Omega_1)\times L^2(\Omega_1)
\times H^1_{\Gamma_2}(\Omega_2)\times L^2(\Omega_2):y=z\text{ on }\I\},
\]
where $H^1_{\Gamma_j}(\Omega_j)=\{v\in H^1(\Omega_j):v=0\text{ on }\Gamma_j\}$, $j=1,2$. We endow $\Hh$ with the norm
\begin{equation}\tag{2.1}
	\norm{(y,u,z,w)}_{\Hh}^2=\int_{\Omega_1}(|\nabla y|^2+|u|^2)\dd+\int_{\Omega_2}(k|\nabla z|^2+|w|^2)\dd.
\end{equation}

All spaces are complexified when considering the resolvent. For $(y,z)$ satisfying the trace conditions, the piecewise function $Y=y$ in $\Omega_1$, $Y=z$ in $\Omega_2$ belongs to $H_0^1(\Omega)$ by the Sobolev gluing property. The global Poincar\'e inequality yields
\[
\norm{y}_{L^2(\Omega_1)}^2+\norm{z}_{L^2(\Omega_2)}^2
\le C(\norm{\nabla y}_{L^2(\Omega_1)}^2+k\norm{\nabla z}_{L^2(\Omega_2)}^2).
\]
Thus (2.1) is a Hilbert norm equivalent to the product energy norm, even if one of the exterior boundary portions is empty.

Setting $u=y_t$, $w=z_t$, and $U=(y,u,z,w)$, system (1.2) can be rewritten as
\begin{equation}\tag{2.2} U_t=\B U,\qquad U(0)=U_0,\end{equation}
where $\B:D(\B)\subset\Hh\to\Hh$ is defined by
\[
\B(y,u,z,w)=(u,\Delta y,w,k\Delta z-d(x)w),
\]
with domain
\begin{align*}
	D(\B)=\{(y,u,z,w)\in\Hh:\;&y\in H^2(\Omega_1)\cap H^1_{\Gamma_1}(\Omega_1),\quad u\in H^1_{\Gamma_1}(\Omega_1),\\
	&z\in H^2(\Omega_2)\cap H^1_{\Gamma_2}(\Omega_2),\quad w\in H^1_{\Gamma_2}(\Omega_2),\\
	&u=w\text{ on }\I,\quad\partial_{\nu_1}y=-k\partial_{\nu_2}z\text{ on }\I\}.
\end{align*}
The condition $u=w$ on $\I$ is the differentiated transmission relation corresponding to $y=z$ on $\I$.

We record the elliptic regularity fact needed here and in Section 5. Let $a(x)=1$ on $\Omega_1$ and $a(x)=k$ on $\Omega_2$. If $Y\in H_0^1(\Omega)$ satisfies $-\diver(a\nabla Y)=F$ weakly with $F\in L^2(\Omega)$, then
\begin{equation}\tag{2.1a}\label{eq:reg}
	\sum_{i=1}^2\norm{Y|_{\Omega_i}}_{H^2(\Omega_i)}\le C(\norm{F}_{L^2(\Omega)}+\norm{Y}_{H^1(\Omega)}).
\end{equation}
For completeness, the local argument is as follows. Away from $\I$, the usual interior and homogeneous Dirichlet boundary $H^2$ estimates apply. Near $\I$, flatten the interface to $x_n=0$ by a $C^4$ chart. The weak equation becomes a divergence-form equation with uniformly elliptic matrix $a_i A(x)$ on each half-chart, where $A$ is Lipschitz across the flattened interface and $a_1=1$, $a_2=k$. The transformed right-hand side is in $L^2$. For each tangential direction $\alpha<n$, take the difference-quotient test function $-\delta_{-h}^\alpha(\zeta^2\delta_h^\alpha Y)$, with $\zeta$ supported in the chart. Tangential shifts do not cross the interface, so the difference quotients of the coefficient matrix are uniformly bounded. Discrete integration by parts, ellipticity and Young's inequality give
\[
\norm{\zeta\nabla\delta_h^\alpha Y}_{L^2}^2	\le C(\norm{F}_{L^2}^2+\norm{Y}_{H^1}^2),
\]
uniformly for sufficiently small $h$: the source term is bounded using $\norm{\delta_{-h}^\alpha v}_{L^2}\le\norm{\partial_\alpha v}_{L^2}$, and cutoff and coefficient terms are absorbed with an arbitrarily small fraction of the elliptic term. Passing to the limit yields all second derivatives with at least one tangential index. On each half-chart, expanding the equation in distributions then determines $\partial_{nn}Y\in L^2$ because the normal-normal coefficient is bounded away from zero; all other second derivatives and first-order terms are already in $L^2$. A finite covering yields (2.1a). The trace of $Y$ agrees across $\I$, and piecewise Green's formula in the weak equation gives $\partial_{\nu_1}Y|_{\Omega_1}+k\partial_{\nu_2}Y|_{\Omega_2}=0$ in the trace sense. Conversely, these transmission conditions eliminate the interface distribution in $-\diver(a\nabla Y)$.

\begin{proposition}\label{prop:gen}
	The operator $\B$ is maximal dissipative on $\Hh$. Consequently, $\B$ generates a $C_0$-semigroup of contractions $\{e^{t\B}\}_{t\ge0}$ on $\Hh$.
\end{proposition}
\begin{proof}
	Let $U=(y,u,z,w)\in D(\B)$. By integration by parts, using the boundary conditions on $\Gamma_1$ and $\Gamma_2$, together with the transmission conditions, we obtain
	\[
	\Rea\langle\B U,U\rangle_{\Hh}=-\int_{\Omega_2}d(x)|w|^2\dd\le0.
	\]
	Hence $\B$ is dissipative. It remains to prove that $I-\B$ is onto $\Hh$. Let $F=(f_1,f_2,f_3,f_4)\in\Hh$. Solving $(I-\B)U=F$ is equivalent to $u=y-f_1$, $w=z-f_3$, and
	\[
	\begin{cases}y-\Delta y=f_2+f_1&\text{in }\Omega_1,\\z-k\Delta z+d(x)z=f_4+f_3+d(x)f_3&\text{in }\Omega_2,\end{cases}
	\]
	with $y=0$ on $\Gamma_1$, $z=0$ on $\Gamma_2$, $y=z$ and $\partial_{\nu_1}y=-k\partial_{\nu_2}z$ on $\I$.
	Since $F\in\Hh$ and $d\in L^\infty(\Omega_2)$, the right-hand sides belong to the respective $L^2$ spaces. Consider the space
	\[
	V=\{(\varphi,\psi)\in H^1_{\Gamma_1}(\Omega_1)\times H^1_{\Gamma_2}(\Omega_2):\varphi=\psi\text{ on }\I\}.
	\]

	The associated sesquilinear form is
	\[
	a((y,z),(\varphi,\psi))=\int_{\Omega_1}(\nabla y\cdot\nabla\overline\varphi+y\overline\varphi)\dd
	+\int_{\Omega_2}(k\nabla z\cdot\nabla\overline\psi+(1+d)z\overline\psi)\dd.
	\]
	It is continuous and coercive on $V$. By Lax--Milgram, there is a unique weak solution $(y,z)\in V$. Moving the bounded zeroth-order terms to the right-hand side, (2.1a) gives $y\in H^2(\Omega_1)$, $z\in H^2(\Omega_2)$ and the flux condition. Define $u=y-f_1$, $w=z-f_3$. Since $f_1=f_3$ on $\I$, $u=w$ on $\I$, so $U\in D(\B)$ and $(I-\B)U=F$.
		
	To check density, let $F\perp D(\B)$ in $\Hh$ and choose $U\in D(\B)$ with $(I-\B)U=F$. Then $0=\Rea\langle F,U\rangle\ge\norm{U}_{\Hh}^2$, hence $U=F=0$. The domain is therefore dense. Dissipativity and surjectivity give the conclusion by the Lumer--Phillips theorem.
\end{proof}
Therefore, for every $U_0\in\Hh$, problem (2.2) admits a unique mild solution $U\in C([0,\infty);\Hh)$, and for every $U_0\in D(\B)$, the corresponding solution is classical. The natural energy is
\begin{equation}\tag{2.3} E(t)=\tfrac12\norm{U(t)}_{\Hh}^2.\end{equation}
We equip $D(\B)$ with the graph norm
\[
\norm{U}_{D(\B)}:=\norm{U}_{\Hh}+\norm{\B U}_{\Hh}.
\]
For classical solutions, Proposition 2.1 yields
\begin{equation}\tag{2.4} \frac{dE}{dt}=-\int_{\Omega_2}d(x)|z_t|^2\dd=-d_0\int_\omega|z_t|^2\dd,\end{equation}
which shows that the energy is non-increasing.

\begin{theorem}\label{th:decay}
	Under the standing geometric assumptions and (1.1), there exists $C>0$ such that for all $U_0\in D(\B)$,
	\[
	\norm{e^{t\B}U_0}_{\Hh}\le\frac{C}{\ln(2+t)}\norm{U_0}_{D(\B)},\qquad t\ge0.
	\]
\end{theorem}
The proof of Theorem 2.1 relies on a standard abstract logarithmic decay criterion, which will be recalled in Section 3. Therefore, it suffices to establish a suitable resolvent estimate for $\B$.
\begin{theorem}\label{th:res}
	Under the assumptions of Theorem 2.1, there exists a constant $C>0$ such that $i\R\subset\rho(\B)$ and
	\[
	\norm{(i\beta I-\B)^{-1}}_{\mathcal L(\Hh)}\le Ce^{C|\beta|},\qquad \forall\beta\in\R.
	\]
\end{theorem}
The resolvent estimate in Theorem 2.2 will be proved in Section 5. Indeed, since $1\in\rho(\B)$, the graph norm on $D(\B)$ is equivalent to $\norm{(I-\B)U_0}_{\Hh}$, and $e^{t\B}U_0=e^{t\B}(I-\B)^{-1}(I-\B)U_0$.

\section{Preliminaries}
In this section, we collect several auxiliary results that will be used later. We begin with a standard abstract criterion due to Batty and Duyckaerts \cite{r3}, which yields logarithmic decay for bounded semigroups from suitable resolvent estimates on the imaginary axis.

\begin{lemma}[Logarithmic decay criterion, \cite{r3,r26}]\label{lem:dec}
	Let $\tilde{B}$ be the generator of a bounded $C_0$-semigroup
	$\{e^{t\tilde{B}}\}_{t\geq 0}$ on a Banach space $X$. Assume that
	$i\R\subset\rho(\tilde{B})$ and that there exist constants $C>0$
	and $c_0>0$ such that, for all sufficiently large $|\tau|$,
	\[
	\|(i\tau I-\tilde{B})^{-1}\|_{\mathcal L(X)}
	\le Ce^{c_0|\tau|}.
	\]
	Then, for any $l\in\mathcal{N}$, there exist positive constants
	$C_l>0$ and $T_l>0$ such that, for every
	$U_0\in D(\tilde{B}^l)$,
	\[
	\|e^{t\tilde{B}}U_0\|_X
	\le
	\frac{C_l}{\left(\frac{1}{c_0}
	\ln\left(\frac{t}{C_l}\right)\right)^l}
	\|U_0\|_{D(\tilde{B}^l)},\qquad t\ge T_l.
	\]
\end{lemma}
The large-time conclusion follows from the abstract resolvent-to-decay theorem in \cite{r3}; the boundedness of the semigroup extends the estimate to bounded time intervals. Higher powers follow by the semigroup property and commutation with the inverse of the generator (which exists since $0\in\rho(\tilde B)$).

Let $\beta\in\R$. We derive the following refined inequality for the elliptic operator $P\eta=\beta^2\eta+a\Delta\eta$, using a weighted identity of the type in \cite{r20}.

\begin{lemma}\label{lem:scalar}
	Let $G\subset\R^n$ be a bounded domain with $C^4$ boundary and let $a>0$. Suppose $\psi\in C^4(\overline G;\R)$, $\psi\ge0$ on $\overline G$, and $G_0\Subset G$ is open with
	\[
	\min_{\overline G\setminus G_0}|\nabla\psi|>0.
	\]
	No constant-trace or zero-trace condition on $\partial G$ is imposed. Set
	\[\phi=e^{\mu\psi},\quad\ell=\lambda\phi,\quad\theta=e^\ell.\]
	There exist $\mu_0\ge1$, $\kappa_0\ge1$, $c,C>0$ such that for $\mu\ge\mu_0$, $\lambda\ge\kappa_0(\mu+|\beta|)$, and $\eta\in H^2(G;\C)$,
	\begin{align*}\tag{3.1}\label{eq:scalar}
		c\lambda\mu^2\int_G\theta^2\phi(|\nabla\eta|^2+\lambda^2\mu^2\phi^2|\eta|^2)\dd
		&\le \int_G\theta^2|P\eta|^2\dd+\int_{\partial G}V\cdot\nu\ds\notag\\
		&\quad+C\lambda\mu^2\int_{G_0}\theta^2\phi(|\nabla\eta|^2+\lambda^2\mu^2\phi^2|\eta|^2)\dd.
	\end{align*}
	Here $v=\theta\eta$, $A=\beta^2+a|\nabla\ell|^2$, $\Psi=-2a\lambda\mu^2\phi|\nabla\psi|^2$, and the real vector field $V$ is
	\begin{equation}\tag{3.2}\label{eq:flux}
		V=2\Rea\big(2a^2(\nabla\ell\cdot\nabla\overline v)\nabla v-a^2\nabla\ell|\nabla v|^2+aA\nabla\ell|v|^2-a\Psi v\nabla\overline v\big).
	\end{equation}
	All constants are independent of $\beta,\lambda,\mu$ in the stated range. In particular, the coefficient of the flux integral in (3.1) is exactly one.
\end{lemma}
\begin{proof}
	First work with smooth $\eta$. Write $I_1=a\Delta v+Av$ and $\Phi=-a\Delta\ell-\Psi$. Conjugation gives $\theta P\eta=I_1-2a\nabla\ell\cdot\nabla v+(\Phi+\Psi)v$. The product rule yields
	\begin{align*}\tag{3.3}\label{eq:id}
		2\Rea(\theta P\eta\overline{I_1})+\diver V
		&=|I_1|^2+|I_1+\Phi v|^2+X|v|^2\notag\\			&\quad-2a\Rea(\nabla\Psi\cdot v\nabla\overline v)
		+4a^2\sum_{j,m}\ell_{x_jx_m}\Rea(v_{x_j}\overline{v_{x_m}})+2a\Phi|\nabla v|^2,
	\end{align*}
	where $X=2a\diver(A\nabla\ell)+2A\Psi-\Phi^2$. Indeed, the cross term between $-2a\nabla\ell\cdot\nabla v$ and $a\Delta v$ gives the first two terms of $V$ after differentiation, leaving $4a^2 D^2\ell(\nabla v,\nabla\overline v)-2a^2\Delta\ell|\nabla v|^2$. The cross term with $Av$ gives the third flux and $2a\diver(A\nabla\ell)|v|^2$; the term involving $\Psi v$ gives the last flux, $-2a\Psi|\nabla v|^2-2a\Rea(\nabla\Psi\cdot v\nabla\overline v)+2A\Psi|v|^2$. The remaining terms are $|I_1|^2+|I_1+\Phi v|^2-\Phi^2|v|^2$. This proves the identity directly, with the stated normalization.
		
	Put $s=|\nabla\psi|^2$. Then
	\[
	\Phi=a\lambda\mu^2\phi s-a\lambda\mu\phi\Delta\psi,\qquad A=\beta^2+a\lambda^2\mu^2\phi^2s.
	\]
	Expanding $X$, we find
	\begin{align*}
		X={}&2a\lambda\mu\beta^2\phi\Delta\psi-2a\lambda\mu^2\beta^2\phi s
		-a^2\lambda^2\mu^2\phi^2(\Delta\psi)^2\\
		&+2a^2\lambda^2\mu^3\phi^2s\Delta\psi-5a^2\lambda^2\mu^4\phi^2s^2\\
		&+2a^2\lambda^3\mu^3\phi^3(\nabla s\cdot\nabla\psi+s\Delta\psi)
		+2a^2\lambda^3\mu^4\phi^3s^2.
	\end{align*}
	Since $\phi\ge1$, $\lambda\ge\mu\ge1$, $|\beta|\le\lambda$, and the derivatives of $\psi$ are bounded, every term other than the last is bounded in absolute value by $C\lambda^3\mu^3\phi^3$. Thus
	\begin{equation}\tag{3.4} X\ge2a^2\lambda^3\mu^4\phi^3s^2-C\lambda^3\mu^3\phi^3.\end{equation}
	This estimate is global, including the critical set. Furthermore,
	\begin{align*}\tag{3.5}
		4a^2\sum_{j,m}\ell_{x_jx_m}\Rea(v_{x_j}\overline{v_{x_m}})+2a\Phi|\nabla v|^2
		\ge{}&4a^2\lambda\mu^2\phi|\nabla\psi\cdot\nabla v|^2\notag\\
		&+2a^2\lambda\mu^2\phi s|\nabla v|^2-C\lambda\mu\phi|\nabla v|^2,
	\end{align*}
	by $D^2\ell=\lambda\mu\phi D^2\psi+\lambda\mu^2\phi\nabla\psi\otimes\nabla\psi$. Also $|\nabla\Psi|\le C\lambda\mu^3\phi$, so
	\begin{equation}\tag{3.6}
		-2a\Rea(\nabla\Psi\cdot v\nabla\overline v)\ge-C\lambda\mu\phi|\nabla v|^2-C\lambda\mu^5\phi|v|^2.
	\end{equation}
	The last term is bounded by $C\lambda^3\mu^3\phi^3|v|^2$ because $\lambda\ge\mu$. Using $2\Rea(\theta P\eta\overline{I_1})\le|\theta P\eta|^2+|I_1|^2$ in (3.3), canceling $|I_1|^2$, and dropping the remaining nonnegative square and the directional gradient term, we obtain
	\begin{align*}\tag{3.7}\label{eq:pt}
		\theta^2|P\eta|^2+\diver V\ge{}&c_0\lambda\mu^2\phi s|\nabla v|^2+c_0\lambda^3\mu^4\phi^3s^2|v|^2\notag\\
		&-C\lambda\mu\phi|\nabla v|^2-C\lambda^3\mu^3\phi^3|v|^2.
	\end{align*}
	Notice the power $s^2=|\nabla\psi|^4$ in the zeroth-order positive term; it must not be replaced globally by a fixed positive multiple of $s$.
		
	For a measurable $E\subset G$, set
	\[
	J_v(E)=\lambda\mu^2\int_E\phi(|\nabla v|^2+\lambda^2\mu^2\phi^2|v|^2)\dd.
	\]
	On $G\setminus G_0$, let $s_*:=\min_{\overline G\setminus G_0}s>0$. Integrating (3.7), we obtain
	\begin{equation}\tag{3.8}
		c_0\int_G(\lambda\mu^2\phi s|\nabla v|^2+\lambda^3\mu^4\phi^3s^2|v|^2)\dd\le\int_G\theta^2|P\eta|^2\dd+\int_{\partial G}V\cdot\nu\ds+\frac{C}{\mu}J_v(G).
	\end{equation}
	The integral on the left dominates $c_0\min(s_*,s_*^2)J_v(G\setminus G_0)$. Hence, choosing $\mu_0$ sufficiently large and retaining the flux without rescaling,
	\begin{equation}\tag{3.9}
		c_1J_v(G\setminus G_0)\le\int_G\theta^2|P\eta|^2\dd+\int_{\partial G}V\cdot\nu\ds+C J_v(G_0).
	\end{equation}
	Adding $c_1J_v(G_0)$ yields
	\begin{equation}\tag{3.10}
		c_1J_v(G)\le\int_G\theta^2|P\eta|^2\dd+\int_{\partial G}V\cdot\nu\ds+C J_v(G_0).
	\end{equation}
	To pass to $\eta$, use $\nabla v=\theta\nabla\eta+v\nabla\ell$, $\theta\nabla\eta=\nabla v-v\nabla\ell$, and $|\nabla\ell|\le C\lambda\mu\phi$. Both directions give
	\[
	|\nabla v|^2+\lambda^2\mu^2\phi^2|v|^2\asymp\theta^2(|\nabla\eta|^2+\lambda^2\mu^2\phi^2|\eta|^2),
	\]
	with uniform constants. Substitution proves (3.1) with the flux coefficient still exactly one. Finally, smooth functions on the closure are dense in $H^2(G)$ on a $C^4$ domain. The traces of $v$ and $\nabla v$ converge in $L^2(\partial G)$ under this approximation, so every quadratic flux integral converges as well. This extends (3.1) to all $H^2$ functions.
\end{proof}

\section{A global Carleman estimate for an elliptic transmission system}
In this section, we establish a global Carleman estimate for an elliptic transmission system by applying the scalar Carleman estimate derived in Section 3 to each subdomain. The main difficulty lies in controlling the interface terms and eliminating the local remainder terms through a suitable construction of two sets of weight functions.
Let $\beta\in\R$. We consider the following elliptic transmission system:
\begin{equation}\tag{4.1}\label{eq:ell}
	\begin{cases}
		\beta^2p+\Delta p=p_0&\text{in }\Omega_1,\\
		\beta^2q+k\Delta q-i\beta d(x)q=q_0&\text{in }\Omega_2,\\
		p=0&\text{on }\Gamma_1,\\
		q=0&\text{on }\Gamma_2,\\
		p=q,\quad\partial_{\nu_1}p=-k\partial_{\nu_2}q&\text{on }\I,
	\end{cases}
\end{equation}
where $p_0\in L^2(\Omega_1)$ and $q_0\in L^2(\Omega_2)$. We consider piecewise $H^2$ solutions, with all boundary and interface conditions understood in the trace sense.
To begin with, we construct weight functions adapted to the transmission geometry, so that the bulk terms become coercive while the interface contributions remain compatible across $\I$.

\begin{lemma}\label{lem:weights}
	Let $M>0$ and let the standing geometric assumptions hold. There exist $\psi_{ij}\in C^4(\overline{\Omega_i};\R)$, $i,j=1,2$, and two open balls $D_1,D_2\Subset\Omega_1$ with disjoint closures, such that for $j=1,2$,
	\begin{equation}\tag{4.2}
		\begin{cases}
			0<\psi_{1j}<2M&\text{in }\Omega_1,\\
			\psi_{2j}>0&\text{in }\Omega_2,\\
			\psi_{ij}=0,\quad\partial_{\nu_i}\psi_{ij}<0&\text{on }\Gamma_i,\ i=1,2,\\
			\displaystyle\min_{\overline{\Omega_2}\setminus\omega_0}|\nabla\psi_{2j}|>0.&
		\end{cases}
	\end{equation}
	Moreover, these functions satisfy the transmission compatibility conditions
	\begin{equation}\tag{4.3}
		\psi_{1j}=\psi_{2j}=2M,\qquad\partial_{\nu_1}\psi_{1j}=-k\partial_{\nu_2}\psi_{2j}>0\quad\text{on }\I.
	\end{equation}
	Furthermore,
	\begin{equation}\tag{4.4}
		\min_{\overline{\Omega_1}\setminus D_j}|\nabla\psi_{1j}|>0,
	\end{equation}
	and the following comparison inequalities hold:
	\begin{equation}\tag{4.5}
		\min_{\overline D_1}\psi_{12}>\max_{\overline D_1}\psi_{11},\qquad
		\min_{\overline D_2}\psi_{11}>\max_{\overline D_2}\psi_{12}.
	\end{equation}
	One may take $\psi_{21}=\psi_{22}$.
\end{lemma}

The proof of Lemma 4.1 is given in Appendix A. In light of $\psi_{ij}$, we introduce Carleman weight functions by
\[
\phi_{ij}=e^{\mu\psi_{ij}},\quad \ell_{ij}=\lambda\phi_{ij},\quad\theta_{ij}=e^{\ell_{ij}}\quad\text{in }\Omega_i,\quad i,j=1,2,
\]
where $\lambda,\mu$ are large parameters to be specified later.
\begin{remark}
	The construction of $\psi_{ij}$ is inspired by \cite[Lemma 3.2 and Section 6]{r15}, where Doubova, Osses and Puel construct Carleman weights for a parabolic transmission problem with discontinuous diffusion coefficients. For the elliptic transmission system considered here, we prescribe a common constant trace for $\psi_{1j}$ and $\psi_{2j}$ on $\I$. The constant trace also ensures that the tangential derivatives of the weights vanish on $\I$, a property used below to estimate the interface terms. The matching condition $\partial_{\nu_1}\psi_{1j}=-k\partial_{\nu_2}\psi_{2j}$ in (4.3) reflects the coefficients $1$ and $k$ of the Laplacians on the two sides.
\end{remark}
\begin{remark}
	For each fixed $j$, condition (4.4) yields a coercive bulk term on $\Omega_1\setminus D_j$, with a remainder involving $p$ and $\nabla p$ on $D_j$. Since the desired estimate uses only the observation of $q$ on $\omega$, the remainders on $D_1$ and $D_2$ must be absorbed. The two sets of weights are chosen for this purpose. Upon adding the two Carleman estimates, the bulk term associated with the second weight absorbs the remainder on $D_1$, and the bulk term associated with the first weight absorbs the remainder on $D_2$.
\end{remark}
\begin{theorem}\label{th:carleman}
	Under the standing geometric assumptions and (1.1), there exists $C>0$ such that for every $\beta\in\R$, if $\lambda\ge C(1+|\beta|)$, then any piecewise $H^2$ solution $(p,q)$ of (4.1) satisfies
	\begin{equation}\tag{4.6}\label{eq:global}
		\norm{p}_{H^1(\Omega_1)}+\norm{q}_{H^1(\Omega_2)}
		\le Ce^{C\lambda}(\norm{p_0}_{L^2(\Omega_1)}+\norm{q_0}_{L^2(\Omega_2)}+\norm{q}_{L^2(\omega)}).
	\end{equation}
\end{theorem}
\begin{proof}
	The proof is divided into four steps. First, we apply the scalar Carleman estimate separately in $\Omega_1$ and $\Omega_2$ for each $j=1,2$, obtaining an estimate with boundary terms and local remainders on $D_j$ and $\omega_0$. Second, we use the boundary conditions and the interface compatibility of the weights to show that the total boundary contribution is nonpositive. Third, we add the estimates corresponding to $j=1,2$ and use (4.5) to absorb the remainders on $D_1$ and $D_2$. Finally, a cutoff argument controls the remaining local gradient term on $\omega_0$ by the source term and the $L^2(\omega)$ observation of $q$. Removing the weights then yields (4.6).

	\noindent\textbf{Step 1. Reduction to boundary terms.} Choose $\mu$ at least as large as the maximum of the four thresholds in Lemma 3.2, and take $\lambda\ge\kappa_0(\mu+|\beta|)$ with a common $\kappa_0$. For notational simplicity, fix $j\in\{1,2\}$ and omit the second index. Write $p_1=p$, $p_2=q$, $a_1=1$, $a_2=k$, $v_i=\theta_i p_i$. Define
	\[
	\mathcal J_i(E)=\lambda\mu^2\int_E\theta_i^2\phi_i(|\nabla p_i|^2+\lambda^2\mu^2\phi_i^2|p_i|^2)\dd.
	\]
	Lemma 3.2 with $G=\Omega_1$, $G_0=D_j$ and $a=1$ yields
	\begin{equation}\tag{4.7}
		c\mathcal J_1(\Omega_1)\le\int_{\Omega_1}\theta_1^2|\beta^2p+\Delta p|^2\dd+\int_{\partial\Omega_1}V_1\cdot\nu_1\ds+C\mathcal J_1(D_j),
	\end{equation}
	where
	\begin{equation}\tag{4.8}
		\begin{aligned}
			V_1&=2\Rea\big(2(\nabla\ell_1\cdot\nabla\overline v_1)\nabla v_1-\nabla\ell_1|\nabla v_1|^2+A_1\nabla\ell_1|v_1|^2-\Psi_1v_1\nabla\overline v_1\big),\\
			A_1&=\beta^2+|\nabla\ell_1|^2,\qquad\Psi_1=-2\lambda\mu^2\phi_1|\nabla\psi_1|^2.
		\end{aligned}
	\end{equation}
	Similarly, in $\Omega_2$ with $G_0=\omega_0$ and $a=k$,
	\begin{equation}\tag{4.9}
		c\mathcal J_2(\Omega_2)\le\int_{\Omega_2}\theta_2^2|\beta^2q+k\Delta q|^2\dd+\int_{\partial\Omega_2}V_2\cdot\nu_2\ds+C\mathcal J_2(\omega_0),
	\end{equation}
	where
	\begin{equation}\tag{4.10}
		\begin{aligned}
			V_2&=2\Rea\big(2k^2(\nabla\ell_2\cdot\nabla\overline v_2)\nabla v_2-k^2\nabla\ell_2|\nabla v_2|^2\\
			&\hspace{20mm}+kA_2\nabla\ell_2|v_2|^2-k\Psi_2v_2\nabla\overline v_2\big),\\
			A_2&=\beta^2+k|\nabla\ell_2|^2,\qquad\Psi_2=-2k\lambda\mu^2\phi_2|\nabla\psi_2|^2.
		\end{aligned}
	\end{equation}
	The constants $c,C$ are common to both estimates, by taking the smaller coercivity constant and the larger remainder constant, without multiplying either inequality by a different factor. Adding (4.7) and (4.9) gives
	\begin{align*}\tag{4.11}
		c(\mathcal J_1(\Omega_1)+\mathcal J_2(\Omega_2))\le{}&\sum_{i=1}^2\int_{\Omega_i}\theta_i^2|\beta^2p_i+a_i\Delta p_i|^2\dd\notag\\
		&+C(\mathcal J_1(D_j)+\mathcal J_2(\omega_0))
		+\sum_{i=1}^2\int_{\partial\Omega_i}V_i\cdot\nu_i\ds.
	\end{align*}
	In particular, the two fluxes have exactly the same normalization, which is essential for the transmission cancellation.

	\noindent\textbf{Step 2. Estimation of boundary terms.} We first treat the exterior boundary contributions on $\Gamma_1$ and $\Gamma_2$, and then estimate the interface terms on $\I$.
	Since $v_1=\theta_1p$ and $p$ vanishes on $\Gamma_1$, the tangential derivative of $v_1$ also vanishes there. Recalling (4.8), we obtain
	\begin{equation}\tag{4.12}
		\int_{\Gamma_1}V_1\cdot\nu_1\ds=2\int_{\Gamma_1}\theta_1^2\partial_{\nu_1}\ell_1|\partial_{\nu_1}p|^2\ds\le0.
	\end{equation}
	Similarly,
	\begin{equation}\tag{4.13}
		\int_{\Gamma_2}V_2\cdot\nu_2\ds=2k^2\int_{\Gamma_2}\theta_2^2\partial_{\nu_2}\ell_2|\partial_{\nu_2}q|^2\ds\le0.
	\end{equation}
	Combining (4.12) and (4.13), we obtain
	\begin{equation}\tag{4.14}
		\sum_{i=1}^2\int_{\partial\Omega_i}V_i\cdot\nu_i\ds\le\int_\I(V_1\cdot\nu_1+V_2\cdot\nu_2)\ds.
	\end{equation}
	Recalling (4.2)--(4.5), one readily verifies that on $\I$,
	\begin{equation}\tag{4.15}
		\phi_1=\phi_2,\quad\ell_1=\ell_2,\quad\theta_1=\theta_2,\quad\nabla_\tau\ell_1=\nabla_\tau\ell_2=0,\quad\partial_{\nu_1}\ell_1=-k\partial_{\nu_2}\ell_2.
	\end{equation}
	Consequently, using $v_1=\theta_1p$, $v_2=\theta_2q$ and the transmission conditions in (4.1), we arrive at
	\begin{equation}\tag{4.16}
		v_1=v_2,\qquad\nabla_\tau v_1=\nabla_\tau v_2,\qquad\partial_{\nu_1}v_1=-k\partial_{\nu_2}v_2\quad\text{on }\I.
	\end{equation}

	We give a pointwise computation of all interface terms (valid almost everywhere in the trace sense). On $\I$ denote
	\[
	\phi=\phi_1=\phi_2,\quad L=\partial_{\nu_2}\ell_2<0,\quad
	v=v_1=v_2,\quad b=\partial_{\nu_2}v_2,\quad T=\nabla_\tau v_2.
	\]
	In particular, $\partial_{\nu_1}\ell_1=-kL$, $\partial_{\nu_1}v_1=-kb$, $\nabla_\tau v_1=T$. The contribution of $A_i$ to half the total flux is
	\begin{align*}\tag{4.17}
		Z&=A_1\partial_{\nu_1}\ell_1|v|^2+kA_2\partial_{\nu_2}\ell_2|v|^2\notag\\
		&=[-kL(\beta^2+k^2L^2)+kL(\beta^2+kL^2)]|v|^2\notag\\
		&=k^2(1-k)L^3|v|^2.
	\end{align*}
	Thus the terms in $\beta^2$ cancel exactly. Since $\Psi_i=-2a_i|\nabla\ell_i|^2/(\lambda\phi)$ on $\I$,
	\[
	\Psi_1-\Psi_2=\frac{2k(1-k)}{\lambda\phi}L^2.
	\]
	The mixed term is therefore
	\begin{align*}\tag{4.18}
		R&=-\Rea(\Psi_1v\partial_{\nu_1}\overline v_1+k\Psi_2v\partial_{\nu_2}\overline v_2)\notag\\
		&=\frac{2k^2(1-k)}{\lambda\phi}L^2\Rea(v\overline b)\notag\\
		&\le\frac{k^2(1-k)}{\lambda\phi}(|L||b|^2+|L|^3|v|^2).
	\end{align*}
	For the quadratic gradient terms the coefficient on the second side is $k^2$, as dictated by (4.10). More precisely, the contribution from the first side is
	\begin{equation}\tag{4.19}
		Q_1=2\Rea((\nabla\ell_1\cdot\nabla\overline v_1)\partial_{\nu_1}v_1)-\partial_{\nu_1}\ell_1|\nabla v_1|^2=(-kL)(k^2|b|^2-|T|^2),
	\end{equation}
	and that from the second side is
	\begin{equation}\tag{4.20}
		Q_2=k^2[2\Rea((\nabla\ell_2\cdot\nabla\overline v_2)\partial_{\nu_2}v_2)-\partial_{\nu_2}\ell_2|\nabla v_2|^2]=k^2 L(|b|^2-|T|^2).
	\end{equation}
	Adding gives
	\begin{equation}\tag{4.21}
		Q_1+Q_2=k^2(1-k)L|b|^2+k(1-k)L|T|^2.
	\end{equation}
	Since the total flux divided by two equals $Q_1+Q_2+Z+R$, combining (4.17), (4.18) and (4.21) gives
	\begin{align*}\tag{4.22}\label{eq:negative}
		\tfrac12(V_1\cdot\nu_1+V_2\cdot\nu_2)
		\le{}&-k^2(1-k)\left(1-\frac1{\lambda\phi}\right)(|L||b|^2+|L|^3|v|^2)\notag\\
		&-k(1-k)|L||T|^2\le0,
	\end{align*}
	provided $\lambda\phi\ge1$, which holds because $\lambda\ge1$ and $\phi\ge1$. In particular no sign condition on the traces of $p,q$ is needed. Combining (4.11), (4.14) and (4.22), and dividing only now by the common positive $c$, gives
	\begin{align*}\tag{4.23}
		\mathcal J_1(\Omega_1)+\mathcal J_2(\Omega_2)
		\le{}&C\sum_{i=1}^2\int_{\Omega_i}\theta_i^2|\beta^2p_i+a_i\Delta p_i|^2\dd\notag\\
		&+C(\mathcal J_1(D_j)+\mathcal J_2(\omega_0)).
	\end{align*}

	\noindent\textbf{Step 3. Absorption of the integrals over $D_1$ and $D_2$.} We restore the indices $i,j$ and keep $\mu$ fixed as in Step 1. Since $\phi_{ij}=e^{\mu\psi_{ij}}$, the strict inequalities in (4.5) imply that
	\[
	\delta_0:=\min\left\{\inf_{D_1}\phi_{12}-\sup_{D_1}\phi_{11},\ \inf_{D_2}\phi_{11}-\sup_{D_2}\phi_{12}\right\}>0.
	\]
	Hence, for $j\in\{1,2\}$, fix $j'=3-j$. We have $\phi_{1j'}-\phi_{1j}\ge\delta_0$ and
	\begin{equation}\tag{4.24}
		\theta_{1j}^2\phi_{1j}^m\le e^{-2\lambda\delta_0}\theta_{1j'}^2\phi_{1j'}^m\quad\text{in }D_j,\quad m=1,3.
	\end{equation}

	Let $\mathcal J_{ij}$ denote the restored weighted integrals. Applying (4.24) to both terms yields
	\begin{equation}\tag{4.25}
		\mathcal J_{1j}(D_j)\le e^{-2\lambda\delta_0}\mathcal J_{1j'}(\Omega_1).
	\end{equation}
	Summing (4.23) in $j$ and increasing the threshold for $\lambda$ so that $Ce^{-2\lambda\delta_0}\le1/2$, we absorb both remainders and obtain
	\begin{align*}\tag{4.26}
		\sum_{j=1}^2\big(\mathcal J_{1j}(\Omega_1)+\mathcal J_{2j}(\Omega_2)\big)
		\le{}&C\sum_{j=1}^2\left(\int_{\Omega_1}\theta_{1j}^2|\beta^2p+\Delta p|^2\dd\right.\notag\\
		&\left.+\int_{\Omega_2}\theta_{2j}^2|\beta^2q+k\Delta q|^2\dd+\mathcal J_{2j}(\omega_0)\right).
	\end{align*}
	Because $\mu$ has been fixed independently of $\beta$, so has $\delta_0$. Consequently the new lower bound on $\lambda$ can be written as $C(1+|\beta|)$.

	\noindent\textbf{Step 4. Reduction to the $L^2(\omega)$ observation.} Choose $\chi\in C_c^\infty(\omega;[0,1])$ with $\chi=1$ on a neighborhood of $\overline{\omega_0}$. Multiply the second equation of (4.1) by $\chi^2\overline q$, integrate over $\Omega_2$, and take real parts. Since the damping term is purely imaginary and the cutoff is compactly supported, we obtain
	\begin{align*}
		k\int_{\Omega_2}\chi^2|\nabla q|^2\dd={}&\beta^2\int_{\Omega_2}\chi^2|q|^2\dd
		-2k\Rea\int_{\Omega_2}\chi\overline q\nabla\chi\cdot\nabla q\dd\\
		&-\Rea\int_{\Omega_2}q_0\chi^2\overline q\dd.
	\end{align*}
	The mixed term is bounded by $(k/2)\int\chi^2|\nabla q|^2+C\int_\omega|q|^2$. The source term is bounded by $C\norm{q_0}_{L^2(\Omega_2)}^2+C\norm{q}_{L^2(\omega)}^2$. Absorbing gives
	\begin{equation}\tag{4.27}
		\norm{\nabla q}_{L^2(\omega_0)}^2\le C\norm{q_0}_{L^2(\Omega_2)}^2+C(1+\beta^2)\norm{q}_{L^2(\omega)}^2.
	\end{equation}
	The $1$ in $1+\beta^2$ is needed for a bound valid also at low frequency. From (4.1) and the support of $d$,
	\[
	\norm{\beta^2q+k\Delta q}_{L^2(\Omega_2)}^2\le 2\norm{q_0}_{L^2(\Omega_2)}^2+2d_0^2\beta^2\norm{q}_{L^2(\omega)}^2.
	\]
	With $\mu$ fixed, all $\phi_{ij}$ have positive lower bounds at least one and finite upper bounds independent of $\lambda,\beta$. The left side of (4.26) therefore controls $\norm{p}_{H^1}^2+\norm{q}_{H^1}^2$ for $\lambda\ge1$. The weights $\theta_{ij}^2$ and every polynomial factor in $\lambda,\beta$ on its right side are bounded by $Ce^{C\lambda}$, since $|\beta|\le\lambda$. Using (4.27), we conclude
	\[
	\norm{p}_{H^1(\Omega_1)}^2+\norm{q}_{H^1(\Omega_2)}^2\le Ce^{C\lambda}(\norm{p_0}_{L^2(\Omega_1)}^2+\norm{q_0}_{L^2(\Omega_2)}^2+\norm{q}_{L^2(\omega)}^2).
	\]
	Taking square roots and adjusting the constants yields (4.6).
\end{proof}

\section{Resolvent estimate}
We prove Theorem 2.2 for the transmission system (1.2). The damping acts on the second component, with $\omega\subset\Omega_2$ in (1.1).
\begin{proof}[Proof of Theorems 2.2 and 2.1]
	We divide the proof into two steps.
	
	\noindent\textbf{Step 1.} We first prove that $i\R\subset\rho(\B)$.
	By Proposition 2.1, $1\in\rho(\B)$. Estimate (2.1a), applied to the displacement components of any $U\in D(\B)$, and the expression for $\B U$, imply
	\[
	\norm{y}_{H^2(\Omega_1)}+\norm{z}_{H^2(\Omega_2)}+\norm{u}_{H^1(\Omega_1)}+\norm{w}_{H^1(\Omega_2)}\le C(\norm{U}_{\Hh}+\norm{\B U}_{\Hh}).
	\]
	Indeed, $-\Delta y$ and $-k\Delta z$ are controlled by the second and fourth components of $\B U$ and the bounded damping term. The first and third components of $\B U$ control the gradients of $u,w$. Rellich compactness on the two subdomains yields the compact embedding $D(\B)\hookrightarrow\Hh$ for the graph norm. Therefore $(I-\B)^{-1}$ is compact. The factorization
	\[
	i\beta I-\B=\big[I+(i\beta-1)(I-\B)^{-1}\big](I-\B)
	\]
	shows that $i\beta I-\B:D(\B)\to\Hh$ is Fredholm of index zero for each $\beta\in\R$. It suffices to prove injectivity.

	For $\beta=0$, let $U=(y,u,z,w)\in\ker(\B)$. Then
	\begin{equation}\tag{5.1}
		\begin{cases}u=0,\quad\Delta y=0&\text{in }\Omega_1,\\w=0,\quad k\Delta z-d(x)w=0&\text{in }\Omega_2,\\y=0\text{ on }\Gamma_1,\quad z=0\text{ on }\Gamma_2,\\y=z,\quad\partial_{\nu_1}y=-k\partial_{\nu_2}z&\text{on }\I.\end{cases}
	\end{equation}
	Since $w=0$, multiplying the elliptic equations by $\overline y$ and $\overline z$, respectively, and integrating by parts gives
	\begin{equation}\tag{5.2}
		\int_{\Omega_1}|\nabla y|^2\dd+k\int_{\Omega_2}|\nabla z|^2\dd=0.
	\end{equation}
	The exterior boundary terms vanish and the interface terms cancel by the transmission conditions. It follows from (2.1) that $U=0$, and hence $0\in\rho(\B)$.
	For $\beta\ne0$, let $U=(y,u,z,w)\in\ker(i\beta I-\B)$. Then
	\begin{equation}\tag{5.3}
		\begin{cases}i\beta y-u=0,\quad-\Delta y+i\beta u=0&\text{in }\Omega_1,\\i\beta z-w=0,\quad-k\Delta z+(i\beta+d)w=0&\text{in }\Omega_2,\\y=0\text{ on }\Gamma_1,\quad z=0\text{ on }\Gamma_2,\\y=z,\quad\partial_{\nu_1}y=-k\partial_{\nu_2}z&\text{on }\I.\end{cases}
	\end{equation}
	Eliminating $u$ and $w$, we obtain
	\begin{equation}\tag{5.4}
		\begin{cases}\beta^2y+\Delta y=0&\text{in }\Omega_1,\\\beta^2z+k\Delta z-i\beta d(x)z=0&\text{in }\Omega_2,\\y=0\text{ on }\Gamma_1,\quad z=0\text{ on }\Gamma_2,\\y=z,\quad\partial_{\nu_1}y=-k\partial_{\nu_2}z&\text{on }\I.\end{cases}
	\end{equation}
	Testing the first equation by $\overline y$ and the second by $\overline z$, integrating by parts and taking the imaginary part of their sum gives
	\begin{equation}\tag{5.5}
		|\beta|\int_{\Omega_2}d(x)|z|^2\dd=0.
	\end{equation}
	Here the boundary terms cancel as in (5.2). Since $\beta\ne0$ and $d=d_0>0$ on $\omega$, it follows that $\norm{z}_{L^2(\omega)}=0$. Applying Theorem 4.1 with $p=y$, $q=z$ and $p_0=q_0=0$ yields $y=z=0$. By (5.3), $u=w=0$ as well. This proves that $i\R\subset\rho(\B)$.
	
	\noindent\textbf{Step 2.} We now prove the resolvent estimate $\norm{(i\beta I-\B)^{-1}}_{\mathcal L(\Hh)}\le Ce^{C|\beta|}$. Let $F=(f^0,f^1,g^0,g^1)\in\Hh$ and $U=(y^0,y^1,z^0,z^1)\in D(\B)$ satisfy $(i\beta I-\B)U=F$. Then
	\begin{equation}\tag{5.6}
		\begin{cases}i\beta y^0-y^1=f^0&\text{in }\Omega_1,\\-\Delta y^0+i\beta y^1=f^1&\text{in }\Omega_1,\\i\beta z^0-z^1=g^0&\text{in }\Omega_2,\\-k\Delta z^0+(i\beta+d(x))z^1=g^1&\text{in }\Omega_2.\end{cases}
	\end{equation}
	Eliminating $y^1$ and $z^1$ and using the conditions in $D(\B)$, we obtain
	\begin{equation}\tag{5.7}
		\begin{cases}\beta^2y^0+\Delta y^0=-(f^1+i\beta f^0)&\text{in }\Omega_1,\\\beta^2z^0+k\Delta z^0-i\beta d(x)z^0=-(g^1+(i\beta+d(x))g^0)&\text{in }\Omega_2,\\y^0=0\text{ on }\Gamma_1,\quad z^0=0\text{ on }\Gamma_2,\\y^0=z^0,\quad\partial_{\nu_1}y^0=-k\partial_{\nu_2}z^0&\text{on }\I.\end{cases}
	\end{equation}
	Since $d\in L^\infty(\Omega_2)$, by the global Poincar\'e inequality in Section 2,
	\begin{equation}\tag{5.8}
		\norm{f^1+i\beta f^0}_{L^2(\Omega_1)}+\norm{g^1+(i\beta+d)g^0}_{L^2(\Omega_2)}\le C(1+|\beta|)\norm{F}_{\Hh}.
	\end{equation}
	Applying Theorem 4.1 with $\lambda=C(1+|\beta|)$ and using (5.8), we obtain
	\begin{equation}\tag{5.9}
		\norm{y^0}_{H^1(\Omega_1)}+\norm{z^0}_{H^1(\Omega_2)}\le Ce^{C|\beta|}(\norm{F}_{\Hh}+\norm{z^0}_{L^2(\omega)}).
	\end{equation}

	To estimate the observation term, test the first and second equations in (5.7) by $\overline{y^0}$ and $\overline{z^0}$, respectively. Integration by parts gives
	\begin{align*}\tag{5.10}
		\int_{\Omega_1}(\beta^2y^0+\Delta y^0)\overline{y^0}\dd&=\int_{\Omega_1}(\beta^2|y^0|^2-|\nabla y^0|^2)\dd+\int_\I\overline{y^0}\partial_{\nu_1}y^0\ds,\\
		\int_{\Omega_2}(\beta^2z^0+k\Delta z^0-i\beta dz^0)\overline{z^0}\dd&=\int_{\Omega_2}(\beta^2|z^0|^2-k|\nabla z^0|^2)\dd\notag\\
		&\quad-i\beta\int_{\Omega_2}d|z^0|^2\dd+k\int_\I\overline{z^0}\partial_{\nu_2}z^0\ds.\tag{5.11}
	\end{align*}
	The interface terms cancel upon addition. Taking imaginary parts and using (5.7) yields
	\begin{align*}\tag{5.12}
		|\beta|\int_{\Omega_2}d|z^0|^2\dd\le{}&\norm{f^1+i\beta f^0}_{L^2(\Omega_1)}\norm{y^0}_{L^2(\Omega_1)}\notag\\
		&+\norm{g^1+(i\beta+d)g^0}_{L^2(\Omega_2)}\norm{z^0}_{L^2(\Omega_2)}.
	\end{align*}
	Let $X=\norm{y^0}_{H^1(\Omega_1)}+\norm{z^0}_{H^1(\Omega_2)}$ and $F_*=\norm{F}_{\Hh}$. For $|\beta|\ge1$, dividing (5.12) by $|\beta|d_0$ and using (5.8), we obtain
	\begin{equation}\tag{5.13}
		\norm{z^0}_{L^2(\omega)}\le C F_*^{1/2}X^{1/2}.
	\end{equation}
	Combining (5.9) and (5.13), and applying Young's inequality to the term $Ce^{C|\beta|}F_*^{1/2}X^{1/2}$, we find
	\begin{equation}\tag{5.14}
		X\le Ce^{C|\beta|}F_*+\tfrac12 X+Ce^{2C|\beta|}F_*\quad\Longrightarrow\quad X\le Ce^{C'|\beta|}F_*.
	\end{equation}
	The velocity components must also be recovered. From (5.6), $y^1=i\beta y^0-f^0$ and $z^1=i\beta z^0-g^0$. Hence
	\[
	\norm{y^1}_{L^2(\Omega_1)}+\norm{z^1}_{L^2(\Omega_2)}\le |\beta| X+CF_*\le Ce^{C''|\beta|}F_*,\qquad |\beta|\ge1.
	\]
	Together with (5.14), this gives the desired full energy-space estimate at high frequency. For $|\beta|\le1$, the map $\beta\mapsto(i\beta I-\B)^{-1}$ is continuous in $\mathcal L(\Hh)$ by Step 1 and hence uniformly bounded on $[-1,1]$. Thus
	\[
	\norm{(i\beta I-\B)^{-1}}_{\mathcal L(\Hh)}\le Ce^{C|\beta|},\qquad \beta\in\R.
	\]
	This proves Theorem 2.2. Theorem 2.1 now follows from Lemma 3.1 with $l=1$, using the contraction property in Proposition 2.1. In particular, the exponent of $\ln(2+t)$ in the state norm is one, because the Carleman parameter is linear in $1+|\beta|$.

\end{proof}

\begin{remark}
	In terms of the physical energy (2.3), Theorem 2.1 gives
	\[
	E(t)\le \frac{C}{[\ln(2+t)]^2}\norm{U_0}_{D(\B)}^2.
	\]
	This is the squared state-norm estimate; it does not assert optimality of the decay rate for every geometry. The constants may depend on $k$, the domains and $\omega$, but are independent of $t$ and $\beta$.
\end{remark}

\appendix
\section{Proof of Lemma 4.1}
In this appendix, we give the construction of the weight functions used in the global Carleman estimate of Section 4. We first establish two geometric lemmas, which are then used to prove Lemma 4.1.
\begin{lemma}\label{lem:exchange}
	Let $G\subset\R^n$ be a connected open set with $n\ge2$, and let $U\subset G$ be a connected open subset. Let $K_1,K_2\Subset U$ be two disjoint closed Euclidean balls. Then there exists a smooth diffeomorphism $H:G\to G$ such that
	\[
	\supp(H-\id)\Subset U,\qquad H(K_1)=K_2,\qquad H(K_2)=K_1.
	\]
	In particular, $H$ is the identity in a neighborhood of $\partial G$.
\end{lemma}

\begin{proof}
	Write $K_i=\overline B(a_i,r_i)$, $i=1,2$. The complement of any finite set of points in a connected open subset of $\R^n$, $n\ge2$, is path connected: a polygonal path can be modified inside small balls about the excluded points to avoid them. Choose $c\in U\setminus\{a_1,a_2\}$. First move $a_1$ to $c$ along a path in $U\setminus\{a_2\}$, then move $a_2$ to $a_1$ in $U\setminus\{c\}$, and finally move $c$ to $a_2$ in $U\setminus\{a_1\}$. The paths may be smoothed and parametrized to be constant near the endpoints. This produces smooth center paths $\gamma_i:[0,1]\to U$ with $\gamma_i(0)=a_i$, $\gamma_1(1)=a_2$, $\gamma_2(1)=a_1$, and $\gamma_1(t)\ne\gamma_2(t)$ for every $t$.
		
	By compactness of the paths,
	\[
	\min_t|\gamma_1(t)-\gamma_2(t)|>0,\qquad
	\min_{i,t}\operatorname{dist}(\gamma_i(t),\R^n\setminus U)>0
	\]
	(the second restriction is unnecessary when $U=\R^n$). Choose $\rho>0$ smaller than $r_1,r_2$ and one quarter of these positive distances. Shrink the two balls radially to radius $\rho$ with centers fixed, transport these smaller balls along the paths, and expand them at the destination centers to the target radii $r_2,r_1$, respectively. Throughout the process the images of the two closed balls are disjoint and compactly contained in $U$. The three stages can be smoothly joined by time reparametrizations constant near the joining times. This defines a smooth isotopy $h_t$ of $K_1\cup K_2$ as a compact submanifold with boundary in $U$, starting at the inclusion. It is given by translations and positive homotheties on each ball. By the uniform separation and compact containment, the same formulas define an isotopy on slightly enlarged disjoint balls as well.
		
	For clarity, an ambient extension can be obtained directly. On the moving enlarged balls define the time-dependent vector field $W_t=\partial_t h_t\circ h_t^{-1}$. Multiply its restriction on each moving ball by a smooth cutoff that is one on $h_t(K_i)$ and vanishes before the boundary of the enlarged image (transport a fixed radial cutoff by $h_t$). Sum the two cutoff vector fields and extend by zero. This is a smooth time-dependent vector field on $U$ with support in a fixed compact subset of $U$. Its flow exists on $[0,1]$, is a diffeomorphism at each time, and agrees with $h_t$ on $K_1\cup K_2$ by uniqueness of the ordinary differential equation. Its time-one map, extended by the identity on $G\setminus U$, is the desired $H$. This is also a special case of the isotopy extension theorem \cite[Chapter 8, Section 1]{r25}.
\end{proof}
	
\begin{lemma}[Moving finitely many critical points]\label{lem:points}
	Let $G\subset\R^n$ be connected and open, $n\ge2$. Let $P\subset G$ be a finite set and $B_*\Subset G$ a nonempty open ball. There exists a smooth diffeomorphism $g:G\to G$ with $\supp(g-\id)\Subset G$ and $g^{-1}(P)\subset B_*$.
\end{lemma}
\begin{proof}
	If $P$ is empty, take $g=\id$. Otherwise write $P=\{a_1,\ldots,a_N\}$ and choose distinct $b_1,\ldots,b_N\in B_*\setminus P$. Successively move $a_i$ to $b_i$ along a smooth path avoiding the points $b_1,\ldots,b_{i-1},a_{i+1},\ldots,a_N$. Such a path exists by the path-connectedness property used in Lemma A.1. Its image is compactly contained in $G$ and has positive distance from the excluded points. A smooth time-dependent vector field equal to the path velocity at the moving point and supported in a sufficiently small moving ball about it transports $a_i$ to $b_i$, while fixing the excluded points and a neighborhood of $\partial G$. Composing the finitely many time-one diffeomorphisms gives $F$ with $F(P)=\{b_1,\ldots,b_N\}$ and compact support of $F-\id$ in $G$. Take $g=F^{-1}$. Its support is also compactly contained in $G$, and $g^{-1}(P)=F(P)\subset B_*$. This proves the claim.
\end{proof}

We now construct the weights in Lemma 4.1, using the preceding lemmas to obtain the required strict comparison in $\Omega_1$.

\begin{proof}[Proof of Lemma 4.1]
	\noindent\textbf{Step 1. Compatible functions in boundary collars.}
	Since $\I$ is compact and separated from $\Gamma$, choose a sufficiently small tubular neighborhood of $\I$ in $\Omega$. Use the signed distance $r$ to $\I$, negative on the $\Omega_1$ side and positive on the $\Omega_2$ side. The signed distance is $C^4$ in a sufficiently small collar of a $C^4$ hypersurface; its gradient is the unit normal pointing from $\Omega_1$ to $\Omega_2$. Thus $\partial_{\nu_1}r=1$ and $\partial_{\nu_2}r=-1$ on $\I$. Define
	\begin{equation}\tag{A.1}
		\eta=2M+kr\quad\text{on the }\Omega_1\text{ side},\qquad
		\zeta=2M+r\quad\text{on the }\Omega_2\text{ side}.
	\end{equation}
	The collar can be made so narrow that
	\begin{equation}\tag{A.2}
		0<\eta<2M\quad\text{on the }\Omega_1\text{ side},\qquad\zeta>0\quad\text{on the }\Omega_2\text{ side}.
	\end{equation}
	Because $|\nabla r|=1$,
	\begin{equation}\tag{A.3}
		\eta=\zeta=2M,\qquad\partial_{\nu_1}\eta=k=-k\partial_{\nu_2}\zeta>0\quad\text{on }\I,
	\end{equation}
	and their gradients are nonzero throughout the collar.
		
	For $i=1,2$, in a collar of the exterior boundary $\Gamma_i$ (if nonempty), let $r_i$ be the inward distance to $\Gamma_i$. It is $C^4$ for a sufficiently small collar, with $|\nabla r_i|=1$ and $\partial_{\nu_i}r_i=-1$. Choose the collar narrow enough that $0<r_1<2M$ in its interior portion. Define $\widetilde\eta=r_1$ and $\widetilde\zeta=r_2$ in the corresponding collars. Then
	\begin{equation}\tag{A.4}
		\begin{cases}
			0<\widetilde\eta<2M,\quad |\nabla\widetilde\eta|>0&\text{near }\Gamma_1\text{ inside }\Omega_1,\\
			\widetilde\eta=0,\quad\partial_{\nu_1}\widetilde\eta=-1&\text{on }\Gamma_1,\\
			\widetilde\zeta>0,\quad |\nabla\widetilde\zeta|>0&\text{near }\Gamma_2\text{ inside }\Omega_2,\\
			\widetilde\zeta=0,\quad\partial_{\nu_2}\widetilde\zeta=-1&\text{on }\Gamma_2.
		\end{cases}
	\end{equation}
	The interface and exterior collars are disjoint by the geometric assumptions. If $\Gamma_i=\varnothing$, its collar and all associated terms are simply omitted.
		
	\noindent\textbf{Step 2. Extension to the interiors.}
	For sufficiently small $\varepsilon>0$, define $U_{i,\varepsilon}=\{x\in\Omega_i:\operatorname{dist}(x,\partial\Omega_i)<\varepsilon\}$. Let $f_1$ coincide with $\eta$ in the interface collar and with $\widetilde\eta$ in the exterior collar; let $f_2$ coincide with $\zeta$ and $\widetilde\zeta$ on the respective collars. Take the collars wide enough to contain $U_{i,2\varepsilon}$, with the above signs and nonvanishing gradient throughout. Choose $\chi_i\in C^\infty(\overline{\Omega_i};[0,1])$ such that $\chi_i=1$ in $U_{i,\varepsilon}$, and $\chi_i=0$ outside $U_{i,2\varepsilon}$, with support within the collars where $f_i$ is defined. Such cutoffs follow from smooth separation of nested closed and open sets; their products with $f_i$ are extended by zero away from the collars. Set
	\[
	F_1=\chi_1 f_1+(1-\chi_1)M,\qquad F_2=\chi_2 f_2+(1-\chi_2)M.
	\]
	These convex combinations are in $C^4(\overline{\Omega_i})$; positivity and the strict upper bound on the first side follow from the corresponding collar properties and $0<M<2M$. Both functions agree with their collar data near the boundary. In particular,
	\begin{equation}\tag{A.5}
		\begin{cases}
			0<F_1<2M&\text{in }\Omega_1,\\
			F_2>0&\text{in }\Omega_2,\\
			F_i=0,\quad\partial_{\nu_i}F_i<0&\text{on }\Gamma_i,\\
			|\nabla F_i|>0&\text{on }\overline{U_{i,\varepsilon/2}},\\
			F_1=F_2=2M,\quad\partial_{\nu_1}F_1=-k\partial_{\nu_2}F_2>0&\text{on }\I.
		\end{cases}
	\end{equation}
	Here the closure of the collar is taken in $\R^n$ and the gradients are extended continuously to the boundary. Compactness ensures a positive lower bound for the gradient on this closed collar.
		
	\noindent\textbf{Step 3. Morse perturbation and concentration of critical points.}
	Following the critical-point relocation strategy of \cite{r21}, we first perturb $F_i$ while keeping it unchanged near $\partial\Omega_i$. Fix $0<\varepsilon_6<\varepsilon_5<\varepsilon/2$, and choose a smooth cutoff $\rho_i$ equal to zero on $U_{i,\varepsilon_6}$ and one on $\Omega_i\setminus U_{i,\varepsilon_5}$. We may also choose it to be identically one on a neighborhood of this latter closed set relative to $\Omega_i$. By Sard's theorem applied to the $C^3$ map $\nabla F_i:\Omega_i\to\R^n$, there exists an arbitrarily small vector $b_i\in\R^n$ such that $-b_i$ is a regular value of $\nabla F_i$. Consequently $F_i+b_i\cdot x$ is Morse in $\Omega_i$, because at every zero of its gradient the Hessian of $F_i$ is invertible. Set
	\[
	h_i=F_i+\rho_i(b_i\cdot x).
	\]
	On $U_{i,\varepsilon_6}$ this equals $F_i$. On the compact subset $\overline{\Omega_i}\setminus U_{i,\varepsilon_6}$ after excluding the boundary (equivalently, $\{x\in\overline{\Omega_i}:\operatorname{dist}(x,\partial\Omega_i)\ge\varepsilon_6\}$), the positive lower bounds for $F_i$ and, for $i=1$, for $2M-F_1$ are uniform. By taking $|b_i|$ small, we preserve $0<h_1<2M$ and $h_2>0$ everywhere in the interiors. On $\overline{U_{i,\varepsilon_5}}$, the $C^1$ norm of the perturbation can be made less than half the lower bound for $|\nabla F_i|$. Therefore $|\nabla h_i|>0$ throughout that collar. Outside it, $h_i$ is locally $F_i+b_i\cdot x$, and its critical points are nondegenerate. Thus $h_i$ is Morse, and all of its critical points lie in a compact subset of $\Omega_i$. They are finite, since otherwise compactness would give an accumulation point which is a critical point by continuity, contradicting nondegeneracy. We have proved
	\begin{equation}\tag{A.6}
		\begin{cases}
			0<h_1<2M,\quad h_2>0&\text{in their respective interiors},\\
			|\nabla h_i|>0&\text{near }\partial\Omega_i,\\
			h_i=0,\quad\partial_{\nu_i}h_i<0&\text{on }\Gamma_i,\\
			h_1=h_2=2M,\quad\partial_{\nu_1}h_1=-k\partial_{\nu_2}h_2>0&\text{on }\I.
		\end{cases}
	\end{equation}
		
	Choose open balls $B_{11}=B(y_{11},r_{11})$ and $B_{21}=B(y_{21},r_{21})$ such that
	\begin{equation}\tag{A.7}
		\overline B(y_{11},2r_{11})\Subset\Omega_1,\qquad \overline B(y_{21},2r_{21})\Subset\omega_0.
	\end{equation}
	Apply Lemma A.2 with $G=\Omega_i$, $P=\Crit(h_i)$ and $B_*=B_{i1}$. This yields smooth diffeomorphisms $g_{i1}$ with compact support of $g_{i1}-\id$ in $\Omega_i$ and $g_{i1}^{-1}(\Crit(h_i))\subset B_{i1}$. Set $\xi_{i1}=h_i\circ g_{i1}$. Since the derivative of a diffeomorphism is invertible,
	\[
	\Crit(\xi_{i1})=g_{i1}^{-1}(\Crit(h_i))\subset B_{i1}.
	\]
	No new critical points are created. Compact support ensures the diffeomorphisms are the identity in some boundary neighborhood; the functions extend as $C^4$ functions to the closure. It follows that
	\begin{equation}\tag{A.8}
		\begin{cases}
			0<\xi_{11}<2M&\text{in }\Omega_1,\\
			\xi_{21}>0&\text{in }\Omega_2,\\
			\displaystyle\min_{\overline{\Omega_i}\setminus B_{i1}}|\nabla\xi_{i1}|>0,& i=1,2,\\
			\xi_{i1}=0,\quad\partial_{\nu_i}\xi_{i1}<0&\text{on }\Gamma_i,\\
			\xi_{11}=\xi_{21}=2M,\quad\partial_{\nu_1}\xi_{11}=-k\partial_{\nu_2}\xi_{21}>0&\text{on }\I.
		\end{cases}
	\end{equation}
	The gradient minima are positive by continuity, the strict boundary derivative signs, and compactness of the closed complements of the open balls. Notice that no connectivity assumption on a predetermined trimmed interior $\Omega_i\setminus U_{i,\varepsilon_5}$ is needed. Compactly supported diffeomorphisms suffice to preserve the boundary data.

	\noindent\textbf{Step 4. Construction of the second weight by exchanging two balls.}
	Fix the functions $\xi_{11},\xi_{21}$ constructed in Step 3. Put $D_1=B_{11}$, $K_1=\overline D_1$ and $\xi=\xi_{11}$. By (A.7), $K_1$ is compactly contained in $\Omega_1$. The strict interior upper bound in (A.8), together with continuity and compactness, gives
	\[
	m_1:=\max_{K_1}\xi<2M.
	\]
	Choose $C_1=m_1+(2M-m_1)/3$ and $C_2=m_1+2(2M-m_1)/3$. Then
	\begin{equation}\tag{A.9}
		\max_{K_1}\xi<C_1<C_2<2M.
	\end{equation}
	Because $\xi=2M$ on $\I$ and $C_2<2M$, continuity implies that $\xi>C_2$ in a sufficiently small neighborhood of $\I$ on the $\Omega_1$ side. By (A.7), the closed enlarged ball $\overline B(y_{11},2r_{11})$ has positive distance from $\I$. Choose a point $y_{12}\in\Omega_1$ in the aforementioned high-value neighborhood and outside this enlarged ball. By openness and continuity we can take $r_{12}>0$ so small that
	\begin{equation}\tag{A.10}
		\begin{gathered}
			\overline B(y_{12},2r_{12})\Subset\Omega_1,\qquad
			\overline B(y_{12},2r_{12})\cap\overline B(y_{11},2r_{11})=\varnothing,\\
			\min_{\overline B(y_{12},r_{12})}\xi>C_2.
		\end{gathered}
	\end{equation}
	Put $D_2=B(y_{12},r_{12})$, $K_2=\overline D_2$. Both closed balls are disjoint and compactly contained in the connected open set $\Omega_1$. Lemma A.1 with $G=U=\Omega_1$ provides a smooth diffeomorphism $H:\Omega_1\to\Omega_1$ such that
	\[
	H(K_1)=K_2,\quad H(K_2)=K_1,\qquad \supp(H-\id)\Subset\Omega_1.
	\]
	Since $H$ is a homeomorphism, it maps the interiors of these closed balls to the interiors of their images; in particular $H(D_1)=D_2$ and $H(D_2)=D_1$. Define
	\[
	\vartheta_{11}=\xi,\qquad\vartheta_{12}=\xi\circ H.
	\]
	The chain rule gives $\nabla\vartheta_{12}(x)=DH(x)^T\nabla\xi(H(x))$. Invertibility of $DH(x)$ implies
	\[
	\Crit(\vartheta_{11})=\Crit(\xi)\subset D_1,\qquad
	\Crit(\vartheta_{12})=H^{-1}(\Crit(\xi))\subset H^{-1}(D_1)=D_2.
	\]
	Thus the gradients are nonzero outside their respective open balls, including the boundaries of the balls. Because $H$ equals the identity near $\partial\Omega_1$, the boundary gradients remain nonzero; continuity and compactness yield uniform positive lower bounds on $\overline{\Omega_1}\setminus D_j$.
		
	We next verify the strict comparisons on the entire closed balls, rather than just at their centers. Since $H(K_1)=K_2$,
	\[
	\min_{K_1}\vartheta_{12}=\min_{K_2}\xi>C_2>C_1>\max_{K_1}\xi=\max_{K_1}\vartheta_{11}.
	\]
	Similarly, $H(K_2)=K_1$ gives
	\[
	\min_{K_2}\vartheta_{11}=\min_{K_2}\xi>C_2>C_1>\max_{K_1}\xi=\max_{K_2}\vartheta_{12}.
	\]
	In particular,
	\begin{equation}\tag{A.11}
		\min_{K_1}\vartheta_{12}>\max_{K_1}\vartheta_{11},\qquad
		\min_{K_2}\vartheta_{11}>\max_{K_2}\vartheta_{12}.
	\end{equation}
	Although $D_2$ may be close to the interface, its closure is compactly contained in $\Omega_1$. The compact support condition on $H-\id$ guarantees an (a posteriori) boundary neighborhood on which $H=\id$. Consequently $\vartheta_{12}=\xi$ there, so all derivatives up to order four agree with those of $\xi$ at the boundary. Since $H$ maps $\Omega_1$ onto itself, the range $0<\xi<2M$ is also preserved. Hence
	\begin{equation}\tag{A.12}
		\begin{cases}
			0<\vartheta_{1j}<2M&\text{in }\Omega_1,\\
			\vartheta_{1j}=0,\quad\partial_{\nu_1}\vartheta_{1j}<0&\text{on }\Gamma_1,\\
			\vartheta_{1j}=2M,\quad\partial_{\nu_1}\vartheta_{1j}=-k\partial_{\nu_2}\xi_{21}>0&\text{on }\I.
		\end{cases}
	\end{equation}
	Finally define
	\[
	\psi_{1j}=\vartheta_{1j},\qquad \psi_{2j}=\xi_{21},\qquad j=1,2.
	\]
	Since $B_{21}\Subset\omega_0$, (A.8) guarantees the required gradient bound for $\psi_{2j}$ on $\overline{\Omega_2}\setminus\omega_0$. Equations (A.8), (A.11), (A.12), and the critical-point identities verify all of (4.2)--(4.5). This completes the proof.
\end{proof}
\begin{remark}
	The exchange diffeomorphism need not be an involution. Its two set-mapping properties suffice to obtain both strict comparisons and to localize the critical set of the second weight. In the present construction the second weight on $\Omega_2$ is identical to the first, so the interface data for both pairs are exactly the same. The hypotheses $n\ge2$ and connectedness are used for interior point and ball transport, while the separation of $\I$ from $\Gamma$ permits the incompatible boundary values $2M$ and $0$ to be imposed on disjoint boundary components. No geometric control condition on $\omega$ is introduced.
\end{remark}


\begin{thebibliography}{34}
	\bibitem{r1} J. J. Bae, On transmission problem for Kirchhoff type wave equation with a localized nonlinear dissipation in bounded domain, Acta Math. Sci. Ser. B (Engl. Ed.) 32 (2012), 893--906.
	
	\bibitem{r2} C. W. Bardos, G. Lebeau, and J. Rauch, Sharp sufficient conditions for the observation, control, and stabilization of waves from the boundary, SIAM J. Control Optim. 30 (1992), 1024--1065.
	
	\bibitem{r3} C. J. K. Batty and T. Duyckaerts, Non-uniform stability for bounded semigroups on Banach spaces, J. Evol. Equ. 8 (2008), 765--780.
	
	\bibitem{r4} L. Baudouin, A. Mercado, and A. Osses, A global Carleman estimate in a transmission wave equation and application to a one-measurement inverse problem, Inverse Problems 23 (2007), 257--278.
	
	\bibitem{r5} L. Baudouin, P. Godoy, and A. Mercado-Saucedo, Carleman estimates for the wave equation in heterogeneous media with non-convex interface, J. Differential Equations 311 (2022), 1--28.
	
	\bibitem{r6} M. Bellassoued, Carleman estimates and distribution of resonances for the transparent obstacle and application to the stabilization, Asymptot. Anal. 35 (2003), 257--279.
	
	\bibitem{r7} R. Buffe, Stabilization of the wave equation with Ventcel boundary condition, J. Math. Pures Appl. (9) 108 (2017), 207--259.
	
	\bibitem{r8} F. Cardoso and G. Vodev, Boundary stabilization of transmission problems, J. Math. Phys. 51 (2010), 023512, 15 pp.
	
	\bibitem{r9} M. M. Cavalcanti, W. J. Corrêa, C. Roiser, and F. R. Dias Silva, General decay rate estimates and numerical analysis for a transmission problem with locally distributed nonlinear damping, Comput. Math. Appl. 73 (2017), 2293--2318.
	
	\bibitem{r10} M. M. Cavalcanti, E. R. S. Coelho, and V. N. Domingos Cavalcanti, Exponential stability for a transmission problem of a viscoelastic wave equation, Appl. Math. Optim. 81 (2020), 621--650.
	
	\bibitem{r11} S. Chai, Uniform decay rate for the transmission wave equations with variable coefficients, J. Syst. Sci. Complex. 24 (2011), 253--260.
	
	\bibitem{r12} P. Cornilleau and L. Robbiano, Carleman estimates for the Zaremba boundary condition and stabilization of waves, Amer. J. Math. 136 (2014), 393--444.
	
	\bibitem{r13} Y. Cui and Z. Q. Wang, On the asymptotic stability of wave equations coupled by velocities of anti-symmetric type, Chinese Ann. Math. Ser. B 42 (2021), 813--832.
	
	\bibitem{r14} M. Dimassi, A. Wehbe, H. Yazbek, and I. Zaiter, Stabilization of a wave--wave transmission problem with generalized acoustic boundary conditions, Math. Control Relat. Fields 14 (2024), 972--1006.
	
	\bibitem{r15} A. Doubova, A. Osses and J.-P. Puel, Exact controllability to trajectories for semilinear heat equations with discontinuous diffusion coefficients, ESAIM Control Optim. Calc. Var. 8 (2002), 621--661.
	
	\bibitem{r16} F. Du and J. Hao, Energy decay for wave equation of variable coefficients with dynamic boundary conditions and time-varying delay, J. Geom. Anal. 33 (2023), Paper No. 119, 26 pp.
	
	\bibitem{r17} I. K. Fathallah, Logarithmic decay of the energy for an hyperbolic-parabolic coupled system, ESAIM Control Optim. Calc. Var. 17 (2011), 801--835.
	
	\bibitem{r18} X. Fu, Logarithmic decay of hyperbolic equations with arbitrary small boundary damping, Comm. Partial Differential Equations 34 (2009), 957--975.
	
	\bibitem{r19} X. Fu, Sharp decay rates for the weakly coupled hyperbolic system with one internal damping, SIAM J. Control Optim. 50 (2012), 1643--1660.
	
	\bibitem{r20} X. Fu, Q. Lü, and X. Zhang, Carleman Estimates for Second Order Partial Differential Operators and Applications: A Unified Approach, Springer Briefs in Mathematics, Springer, Cham, 2019.
	
	\bibitem{r21} A. V. Fursikov and O. Yu. Imanuvilov, Controllability of Evolution Equations, Lecture Notes Series 34, Research Institute of Mathematics, Seoul National University, Seoul, Korea, 1996.
	
	\bibitem{r22} L. Gagnon, Sufficient conditions for the controllability of wave equations with a transmission condition at the interface, ESAIM Control Optim. Calc. Var. 29 (2023), Paper No. 51, 35 pp.
	
	\bibitem{r23} F. Hassine, Asymptotic behavior of the transmission Euler--Bernoulli plate and wave equation with a localized Kelvin--Voigt damping, Discrete Contin. Dyn. Syst. Ser. B 21 (2016), 1757--1774.
	
	\bibitem{r24} F. Hassine, Logarithmic stabilization of the Euler--Bernoulli transmission plate equation with locally distributed Kelvin--Voigt damping, J. Math. Anal. Appl. 455 (2017), 1765-- 1782.
	
	\bibitem{r25} M. W. Hirsch, Differential Topology, Graduate Texts in Mathematics, Vol. 33, Springer-Verlag, New York, 1976.
	
	\bibitem{r26} G. Hong and H. Hong, Stabilization of transmission system of Kirchhoff plate and wave equations with a localized Kelvin--Voigt damping, J. Evol. Equ. 21 (2021), 2239--2264.
	
	\bibitem{r27} V. Komornik, Decay estimates for the wave equation with internal damping, in Control and estimation of distributed parameter systems: nonlinear phenomena (Vorau, 1993), Internat. Ser. Numer. Math., vol. 118, Birkhäuser, Basel, 1994, pp. 253--266.
	
	\bibitem{r28} G. Lebeau, Équation des ondes amorties, in Algebraic and Geometric Methods in Mathematical Physics (Kaciveli, 1993), A. Boutet de Monvel and V. Marchenko, eds., Math. Phys. Stud., vol. 19, Kluwer Acad. Publ., Dordrecht, 1996, pp. 73--109.
	
	\bibitem{r29} W. Liu and G. H. Williams, The exponential stability of the problem of transmission of the wave equation, Bull. Austral. Math. Soc. 57 (1998), 305--327.
	
	\bibitem{r30} W. Liu, Stabilization and controllability for the transmission wave equation, IEEE Trans. Automat. Control 46 (2001), 1900--1907.
	
	\bibitem{r31} Z. Liu and Q. Zhang, Stability of a string with local Kelvin--Voigt damping and nonsmooth coefficient at interface, SIAM J. Control Optim. 54 (2016), 1859--1871.
	
	\bibitem{r32} A. Mercado-Saucedo, An inverse problem for a transmission wave equation with a flat interface in Rn , Inverse Problems 40 (2024), 055012, 19 pp.
	
	\bibitem{r33} L. Tebou, Stabilization of the wave equation with localized nonlinear damping, J. Differential Equations 145 (1998), 502--524.
	
	\bibitem{r34} Q. Zhang, Polynomial decay of an elastic/viscoelastic waves interaction system, Z. Angew. Math. Phys. 69 (2018), Paper No. 88, 10 pp.
	
\end{thebibliography}
\end{document}